\documentclass[12pt]{amsart}
\usepackage{amsmath,amssymb,amsthm,tikz,array,mathtools,tikz-cd}

\newif\ifhyper\hyperfalse
\ifhyper \usepackage{hyperref} \else  \fi

\usepackage[all]{xy}
\usepackage{tikz}

\newtheorem{PRES}{Presentation}

\newtheorem{thm}{Theorem}[section] %the resolution could also be [subsection]
\newtheorem*{thm*}{Theorem}

\newtheorem*{conj*}{Conjecture}
\newtheorem{cor}[thm]{Corollary}

\newtheorem{lem}[thm]{Lemma}

\newtheorem{rem}[thm]{Remark}

\newcommand{\Z}{\mathbb{Z}}
\newcommand{\N}{\mathbb{N}}

\newcommand{\sg}[1]{\left\langle #1\right\rangle }

\newcommand{\set}[1]{\left\{ #1\right\}}

\def\eg{{e.g. }}
\newcommand\Cref[1]{{Corollary~\ref{#1}}}

\newcommand\Lref[1]{{Lemma~\ref{#1}}}
\newcommand\Pref[1]{{Proposition~\ref{#1}}}

\newcommand\Rref[1]{{Remark~\ref{#1}}}
\newcommand\Sref[1]{{Section~\ref{#1}}}
\newcommand\Tref[1]{{Theorem~\ref{#1}}}

\newcommand\Fref[1]{{Figure~\ref{#1}}}
\newcommand\PRref[1]{{Presentation~\ref{#1}}}
\newcommand\PRrefs[2]{{Presentation~\ref{#1} and~\ref{#2}}}

\numberwithin{equation}{section}

\newcommand\Zent{{\operatorname{Z}}}

\newcommand\card[1]{{\left|{#1}\right|}}
\newcommand\dimcol[2]{{[{#1}\,{:}\,{#2}]}}

\newcommand\ra{{\rightarrow}}

\newcommand\isom{{\,\cong\,}}
\newcommand\s{{\sigma}}
\newcommand\eq[1]{{(\ref{#1})}}
\newcommand\Eq[1]{{Equation~\eq{#1}}}
\newcommand\subjectto{{\,|\,}}
\newcommand\abs[2][]{\left|{#2}\right|_{#1}} % (choose which absolute value is referred to)

\newcommand\trip[3]{{(#1\; #2\; #3)}}
\newcommand\pair[2]{{(#1\; #2)}}
\newcommand\pres[2]{{\sg{#1 \subjectto #2}}}

\title[Stationary $2$-local presentation]{A stationary $2$-local presentation of the alternating groups}

\author{David Garber}
\address{School of Mathematical Sciences, 
Holon Institute of Technology, Holon 5810201, Israel}
\email{garber@hit.ac.il}

\author{Uzi Vishne}
\address{Bar-Ilan University, Ramat Gan 5290002, Israel}
\email{vishne@math.biu.ac.il}

\thanks{}

\makeatletter
\@namedef{subjclassname@2020}{%
	\textup{2020} Mathematics Subject Classification}
\makeatother

\begin{document}

%---------ABSTRACT----------
\begin{abstract}
We provide a stationary $2$-local presentation for the alternating groups via a loose chain of $3$-cycles. As an application, we present the alternating groups as the amalgamated product of smaller alternating groups modulo commutation.
\end{abstract}

\maketitle

%\tableofcontents

%------------Introduction----------
\section{Introduction}

Incorporating combinatorial techniques into the representation theory of algebras and groups, Vershik defined a set of group generators\break $z_1,z_2,\dots,z_n$ to be {\bf{$d$-local}} if $[z_i,z_j]=1$ whenever $\abs{i-j} \geq d$, see~\cite{Vershik} and the references therein. A presentation in terms of generators and relations is {\bf{stationary}} if the set of relations on $x_i,\dots,x_{i+k-1}$ is independent of $i$ within the index range, and {\bf{eventually stationary}} if this holds for $i\geq  i_0$, again see \cite{Vershik}. The best-case scenario for a nonabelian group is being $2$-local, where every two non-adjacent generators commute. For example, the Coxeter presentation of $S_n$, and Artin's presentation of the braid group, are stationary and $2$-local. Utilizing a normal form for elements of~$A_n$, Vershik and Vsemirnov \cite{Vershik} give 
a stationary {\bf{3}}-local presentation for the alternating group~$A_n$.
Permutation statistics of the alternating group, related to specific presentations, was studied by several authors, see \eg \cite{BRR, Yuval, Aviv}.

\smallskip

We prove: 
\begin{thm}
The alternating groups have {\bf{2}}-local presentations: a stationary $2$-local presentation for $A_{2m+1}$, and an eventually stationary $2$-local presentation for $A_{2m+2}$.
\end{thm}
These are given in \Sref{sec:5} as 
\PRrefs{ours}{ours.even}. 
% (enumerated as \ref{ours} because it will be built on a chain of four other presentations):
The proofs pass through a sequence of presentations of the alternating groups, the first four of which are known: 
$$\rm{\ref{CarAn} \ \ra\ \ref{Presx} \ \ra\  \ref{Presy1} \ \ra\  \ref{Pres3loc} \ \ra\  \ref{ours} 
\ra\  \ref{ours.even}}.$$ 

\begin{cor}
The group $A_{\infty}$ of even (finitely supported) permutations on $\N$ (or $\Z$) has a $2$-local stationary presentation.
\end{cor}

We write commutators as $[a,b] = aba^{-1}b^{-1}$, and multiply permutations from the right, as composition of functions. 

\medskip

We start with a computerized verification of presentations for~$A_5$,~$A_7$, and~$A_9$, given in \Sref{sec:2}, which also includes Carmichael's classical presentation (\Pref{CarAn}) in terms of the $3$-cycles $\trip{i}{n-1}{n}$. In \Sref{sec:3} we transform Mitsuhashi's presentation (\PRref{Presx}), 
whose generators are $\pair{1}{2}\pair{i}{i+1}$, to 
\PRref{Presy1}, in which the generators form the tight chain $\trip{i}{i+1}{i+2}$. % 
Similarly to Carmichael's, all the relations in this presentation have the form $z^2 =1$ or $z^3=1$. In \Sref{sec:4} we deduce, for completeness, 
\PRref{Pres3loc}, again in terms of the $3$-cycles $\trip{i}{i+1}{i+2}$. This is the presentation given in \cite{Vershik}, see also \cite[Eqn.~(14)]{OP}. \PRref{ours}, presenting $A_{2m+1}$ in terms of the loose chain $\trip{2i\!-\!1}{2i}{2i\!+\!1}$, is proved in \Sref{sec:5} by removing the even generators from  \PRref{Pres3loc} 
by expressing them as commutators of adjacent odd generators. Adding one extra generator we obtain a $2$-local presentation for $A_{2m+2}$, which is stationary except for the new generator. 

Finally in \Sref{six} we show how the presentations of $S_n$ and $A_n$ lead to presentations of these groups as amalgamated products with commutation.

\section{Carmichael's presentation and presentations of small alternating groups}\label{sec:2}

Carmichael discovered the following elegant presentation:

\begin{PRES}[{\cite[Sec.~48.IV, p.~172]{Car}}]\label{CarAn}
The following is a presentation of $A_{n+1}$: 
$$\sg{z_1,\dots,z_{n-1} \,|\, z_i^3=1, \  (z_iz_j)^2 = 1 \quad (1\leq i< j< n)}.$$ 
\end{PRES}
Carmichael's presentation is obtained by taking  $z_i \mapsto \trip{i}{n}{n\!+\!1}$. This is the presentation of the alternating groups given in the \texttt{ATLAS}~\cite{ATLAS}. 
For $n = 3$, it gives the classical presentation of $A_4$ as the {\bf{tetrahedral group}}:
\begin{lem}\label{A_4}
$A_4 \isom \pres{x,y}{x^3=y^3=(xy)^2=1}$.
\end{lem}

Anticipating the stationary property for the general case, we provide presentations in terms of $3$-cycles for small alternating groups.
In the verification of the following lemmas we used \texttt{Maple 2025} routines \texttt{GroupOrder} and \texttt{Index}, that are part of the library \texttt{GroupTheory}.  One could prove these manually by applying the Todd-Coxeter coset enumeration algorithm.

\begin{lem}\label{A_5}
Let $\Psi_5(x,y)$ denote the relations 
$$x^3 = y^3 =  (xyxy^{-1})^2 = (yxyx^{-1})^2 = 1.$$ 
Then
$$A_5 \isom \pres{w_1, w_2}{\,\Psi_5(w_1,w_2)\,}.$$
\end{lem}
\begin{proof}
The generators $w_1 = \trip{1}{2}{3}$ and $w_2 = \trip{3}{4}{5}$ of~$A_5$ satisfy the given relations, and the group presented in the given manner is computed to have order~$60$.
\end{proof}

\begin{rem}
The set of relations in \Lref{A_5} is minimal. Indeed:
$$\pres{a,b}{a^3=b^3=(abab^{-1})^2=1} \isom A_5 \times \Z_3;
$$
$$\pres{a,b}{a^3=(abab^{-1})^2=(baba^{-1})^2= 1} \isom A_5 \times \Z_4,$$
where the abelian component in each case is generated by the missing relator, namely $(baba^{-1})^2$ and $b^3$, respectively. 
Switching $w_1,w_2$ is clearly an automorphism of $A_5$ as presented above, so these two computations cover the four potential omissions.
\end{rem}
\begin{proof}
In the first case \texttt{Maple} easily confirms that the group is a central extension of $A_5$ by $\Z_3$; but 
$\operatorname{H}^2(A_5,\Z_3) = 0$, so the extension splits.

In the second case, again the group, which we denote by $G$, is a central extension of $A_5$ by $Z = \sg{b^3}$, where $Z \isom \Z_4$ (seen by the fact that the relation $b^{12}=1$ does not change the group). The derived subgroup of $G/Z \isom A_5$ is $G'Z/Z \isom A_5$, but the abelianization is $G/G' \isom Z$, which proves that $G' \isom A_5$; it then follows that $Z \cap G' = 1$ (as $\Zent(A_5) = 1$), which  completes the proof.
\end{proof}

\begin{lem}\label{A_7}
The group $A_7$ has a presentation 
$$G = \pres{w_1, w_2, w_3}{\Psi_5(w_1,w_2),\ \Psi_5(w_2,w_3),\ [w_1,w_3]=[w_3,[w_2,w_1]]=1}.$$
\end{lem}
\begin{proof}
The generators $w_1,w_2$ from the proof of~\Lref{A_5}, and\break
$w_3 = \trip{5}{6}{7}$, satisfy the relations; so there is a projection from the given group $G$ to $A_7$. On the other hand, $\sg{w_1,w_2}$ is a quotient of $A_5$ by \Lref{A_5}, and the index $\dimcol{G}{\sg{w_1,w_2}}$ is computed to be $42 = \dimcol{A_7}{A_5}$.    
\end{proof}

It is a pleasant surprise (which we extend in \Sref{six}) that  $A_9$ can be defined as the amalgamated product $A_7 *_{A_5} A_7$ with one commutativity relation:
\begin{lem}\label{A_9}
The group $A_9$ has a presentation
$$H = \pres{w_1,w_2,w_3,w_4}{\Psi_7(w_1,w_2,w_3),\ \Psi_7(w_2,w_3,w_4),\ 
[w_1,w_4]= 1},$$
where $\Psi_7(w_1,w_2,w_3)$ denotes the defining relations of $A_7$ given in\break \Lref{A_7}.
\end{lem}
\begin{proof}
As in \Lref{A_7}, the generators $w_1$, $w_2$, $w_3$ and $w_4 = \trip{7}{8}{9}$ satisfy the given relations, so there is a projection from the given group $H$ to $A_9$. On the other hand $\sg{w_1,w_2,w_3}$ is a quotient of $A_7$ by \Lref{A_7}, and the index $\dimcol{H}{\sg{w_1,w_2,w_3}}$ is computed to be $72 = \dimcol{A_9}{A_7}$.
\end{proof}

\section{A presentation on $3$-cycles}\label{sec:3}

In any Coxeter group, one may apply a Reidemeister-Schreier algorithm to obtain a presentation for the even part of the group (generated by all $s_is_j$). See \Rref{OPrem} below for more details. 

The outcome for the alternating group is the Bourbaki presentation, see \cite[Eqn.~(2)]{OP}, which we quote from Mitsuhashi \cite[Prop.~2.5]{Mits}; see also \cite{Yuval}.

\begin{PRES}\label{Presx}
The group $A_{n+1}$ is generated by $x_i = (1\,2)(i\,i+1)$, $i = 2,\dots,n$, subject to the relations
\begin{eqnarray}
x_2^3 &=&1;  \label{A1*}\\
x_i^2 & =& 1\quad (i=3,\dots,n); \label{A2*} \\
%(x_2 x_i)^2 & =& 1\quad (i=4,\dots,n); \label{A3*} \\
(x_i x_{i+1})^3 &=&1 \quad (i=2,\dots,n-1);  \label{A4*}\\
%{}[x_i,x_j] & =& 1\quad (3\leq i,j;\  \abs{i-j}>1). \label{A5*} 
{}(x_ix_j)^2 & =& 1\quad (\abs{i-j}>1). \label{A6*}
\end{eqnarray}
\end{PRES}

{}From \PRref{Presx} we deduce the following:

\begin{PRES}\label{Presy1}
There is a presentation of $A_{n+1}$ by the generators $y_1,\dots,y_{n-1}$, 
subject to the relations
\begin{eqnarray}
y_i^3 &= &1 \qquad (i=1,\dots,n-1);\label{B1*}\\
(y_i\cdots y_j)^2 &= &1 \qquad (1 \leq i < j \leq n-1).\label{B2*}
\end{eqnarray}
An isomorphism is given by 
\begin{equation}\label{yidef}
y_i \mapsto (i\,i+1\,i+2).
\end{equation}
\end{PRES}
\begin{proof}
Starting from the relations \eq{A1*}--\eq{A6*} of \PRref{Presx}, substitute $x_i = y_1 \cdots y_{i-1}$ (for $i=2,\dots,n$), equivalently $y_{i-1} = x_{i-1}^{-1}x_i$ where we formally set $x_1=1$.  We obtain the following relations:
\begin{eqnarray}
y_1^3 &=&1;  \label{B1}\\
(y_1 \cdots y_{i})^2 & =& 1\qquad (i=2,\dots,n-1); \label{B2} \\
%(y_1 y_1 \cdots y_i)^2 & =& 1\quad (i=3,\dots,n-1); \label{B3} \\
(y_1 \cdots y_{i-1}\, y_1 \cdots y_{i})^3 &=&1 \qquad (i=2,\dots,n-1);  \label{B4}\\
%{}[y_1 \cdots y_{i-1},\,y_1 \cdots y_j] & =& 1\quad (3\leq i < j \leq n-1). \label{B5} \\
{}(y_1 \cdots y_{i-1}\,y_1 \cdots y_j)^2 & =& 1\qquad (2\leq i < j \leq n-1), \label{B6} 
\end{eqnarray}
where in \eq{A6*} we take $i<j$ and replace $j$ by $j+1$ to obtain \eq{B6} in the given form. 

Let us prove \eq{B1*}. We already have that $y_1^3=1$ from \eq{B1}. Together with 
$\eq{B2}_{i=2}$ (which is the relation $(y_1y_2)^2=1$), and $\eq{B4}_{i=2}$, which yields 
\begin{equation}\label{B4.i=2}
    (y_1^2y_2)^3=1,
\end{equation}
we get by \Lref{A_4} that $\sg{y_1,y_2}  = \sg{y_1^{-1},y_1^2y_2} \isom A_4$, so $y_2^3=1$. Finally, when $i>2$, \eq{B2} reduces \eq{B4} to $y_i^3=1$, so we have \eq{B1*}. Now we may reverse the argument: since we already have $y_1^3=y_2^3=(y_1y_2)^2=1$, \eq{B4.i=2} is redundant. 

For $i>2$, use \eq{B2} to get
$$y_1 \cdots y_{i-1} y_1 \cdots y_j = (y_1 \cdots y_{i-1})^2(y_i \cdots y_j) = y_i \cdots y_j,$$ 
which transforms $\eq{B6}_{i\geq 3}$ to $\eq{B2*}_{i\geq 3}$. 

So \eq{B1*}, $\eq{B2*}_{i\geq 3}$, \eq{B2}, and $\eq{B6}_{i=2}$,  form a defining set of relations for $A_{n+1}$.

Note that \eq{B2} is precisely $\eq{B2*}_{i=1}$. 
Denoting $a = y_2 \cdots y_j$ (for $j\geq 3$), Relation~\eq{B2} is $(y_1a)^2 = 1$, so $ay_1a = y_1^{-1}$ and
$$(y_1a)^{-1}a^{-2}(y_1a) =  
y_1^2(ay_1a)^2(y_1a)^{-1}a^{-2}(y_1a) = y_1^2ay_1y_1a = (y_1^2a)^2.$$
This shows that Relation~$\eq{B6}_{i=2}$, which is $(y_1^2a)^2 = 1$, 
is equivalent to $a^2 = 1$, so $\eq{B6}_{i=2}$ reduces to $\eq{B2*}_{i=2}$, which completes the proof.
\end{proof}

\begin{rem}
For $n = 6$, experimentation shows that this is a minimal presentation: no relation is redundant.
\end{rem}

\section{A presentation with bounded length}\label{sec:4}

We adjust \PRref{Presy1} to obtain a $3$-local presentation with relations of bounded length, essentially given in \cite{Vershik}.

\begin{lem}\label{2222}
    If $u^2=(au)^2=(uc)^2=(auc)^2=1$, then $[a,c]=1$. 
\end{lem}
\begin{proof}
Using $u^2=1$ we are given that $uau^{-1}=a^{-1}$ and $ucu^{-1}=c^{-1}$, so $[a,c^{-1}] = a (ucu^{-1})(uau^{-1})c = (auc)^2=1$.
\end{proof}

\begin{PRES}\label{Pres3loc}
The alternating group $A_{n+1}$ is generated by $y_1,\dots,y_{n-1}$, subject to the relations 
\begin{eqnarray}
y_i^3& =& 1, \label{C1*} \\
(y_iy_{i+1})^2 &=& 1, \label{C2*} \\ 
(y_iy_{i+1}y_{i+2})^2 &=& 1, \label{C3*}
\\  
{}[y_i,y_j] & =& 1 \quad (\abs{j-i}\geq 3). \label{C4*}
\end{eqnarray}
\end{PRES}
\begin{proof}
We keep the set of generators from \PRref{Presy1}, so it suffices to show that each set of relations implies the other. 

First assume \eq{B1*} and \eq{B2*} hold. We immediately get \eq{C1*}=\eq{B1*}. Also, \eq{C2*} and \eq{C3*} are \eq{B2*} for $j=i+1$ and $j = i+2$, respectively. It remains to prove \eq{C4*}, so assume $j\geq i+3$. In \Lref{2222} take $a = y_i$,\ $u = y_{i+1}\cdots y_{j-1}$, and $c = y_j$. Since $i+1<j-1$, every chain containing $u$ is a product of more than one generator, so Relation~\eq{B2*} gives $u^2=(au)^2=(uc)^2=(auc)^2=1$, and thus $[y_i,y_j]=[a,c]=1$.

Conversely, assume \eq{C1*}--\eq{C4*} hold. As \eq{B1*}=\eq{C1*}, we need to prove \eq{B2*}. 
We proceed by induction on $r = j-i$. For $r = 1$ and $r = 2$ the relation $(y_i\cdots y_j)^2 = 1$ holds by \eq{C2*} and \eq{C3*}, respectively. Let $r \geq 3$, and assume all the relations of length $<r$ hold. Using $[y_i,y_j]=1$, we have  
\begin{eqnarray*}
(y_i \cdots y_j)^2 & = & y_i \cdots y_j \cdot y_i \cdots y_j \\
&= &y_i \cdots y_{j-1} y_i y_j y_{i+1} \cdots y_j \\
& = & y_i \cdots y_{j-1} y_i (y_{i+1}\cdots y_{j-1}) \cdot (y_{i+1}\cdots y_{j-1})^{-1} y_j y_{i+1} \cdots y_j \\
& = & (y_{i+1}\cdots y_{j-1})^{-1} (y_{i+1}\cdots y_{j-1})^{-1} \cdot (y_{i+1}\cdots y_{j-1}) y_j y_{i+1} \cdots y_j \\
& = & (y_{i+1}\cdots y_{j-1})^{-1} (y_{i+1}\cdots y_{j-1})^{-1} =1.
\end{eqnarray*}
\end{proof}

\begin{rem}\label{A_6}
The presentation for $A_6$ given by this theorem is 
$$A_6 \isom \pres{y_1,\dots,y_4}{y_i^3=(y_iy_{i+1})^2=(y_1y_2y_3)^2=(y_2y_3y_4)^2=[y_1,y_4]=1}.$$
It is verified by a {\rm\texttt{Maple}} calculation that the relation $(y_2y_3y_4)^2=1$ is redundant.
\end{rem}

\begin{rem}\label{Vershik+}
As noticed in \cite{Vershik}, relation \eq{C3*} is mostly redundant: it suffices to assume $(y_1y_2y_3)^2=1$.     
This follows from \Rref{A_6}, which shows by the stationary property that $(y_iy_{i+1}y_{i+2})^2=1$ follows from $\sg{y_{i-1},y_i,y_{i+1},y_{i+2}} \isom A_6$. 
\end{rem}

\section{$2$-local presentations}\label{sec:5}

We observe that appropriate subsets of the generators of \PRref{Pres3loc} form a $2$-local stationary (resp. eventually stationary) representation for $A_{2m+1}$ (resp. $A_{2m+2}$). 

Similarly to \Lref{2222}, we have:
\begin{lem}\label{3222}
If $u^3=(au)^2=(uc)^2=(auc)^2=1$, then $u = [c,a^{-1}]$.    
\end{lem}
\begin{proof}
Since $uau=a^{-1}$ and $ucu=c^{-1}$, we get
$u^{-1} = u^2 = u(auc)^2u = (uau)ca(ucu) = a^{-1}cac^{-1} = [a^{-1},c]$.
\end{proof}

\subsection{A presentation for $A_{2m+1}$}

\begin{PRES}\label{ours}
The alternating group $A_{2m+1}$ is generated by\break 
$w_1,\dots,w_m$, subject to the following relations: 
\begin{eqnarray}
    w_i^3&=&1; \label{O1*} \\  
(w_iw_{i+1}w_iw_{i+1}^{-1})^2 &=& 1; \\ 
(w_{i+1}w_iw_{i+1}w_i^{-1})^2 &=& 1;\\         
{}[w_{i+2},[w_{i+1},w_{i}]]&=&1;\\
{}[w_i,w_j]&=&1 \qquad \abs{i-j}>1. \label{O5*}
\end{eqnarray}
\end{PRES}
\setcounter{PRES}{0}

Starting from \PRref{Pres3loc}, the key observation is that by taking $a=y_i$, $u = y_{i+1}$ and $c = y_{i+2}$, the relations in \Lref{3222} hold by \eq{C1*}--\eq{C3*}, so 
we have that 
\begin{equation}\label{key}
y_{i+1} = [y_{i+2},y_i^{-1}],
\end{equation}
and may skip half the generators.

\begin{proof}[Proof of \PRref{ours}]
Start from \PRref{Pres3loc}, with $n = 2m$. So~$A_{2m+1}$ is generated by $y_1,\dots,y_{2m-1}$, subject to the relations \eq{C1*}--\eq{C4*}. 
Applying \eq{key}, we may write \begin{equation}\label{subme}
y_{2i} = [y_{2i+1},y_{2i-1}^{-1}]
\end{equation}
for any $i = 1,\dots,m$. Writing $w_j = y_{2j-1}$ ($j=1,\dots,m$), which evaluates to $w_j \mapsto (2j-1\;2j\;2j+1)$, we see that  $A_{2m+1}$ is generated by $w_1,\dots,w_m$, as illustrated by \Fref{y-w}.

\begin{figure}[!h]
$$
\begin{tikzpicture}
\foreach \i in {1,...,9}
  \fill (\i,0) circle (1.5pt);

\foreach \i in {1,...,7}
  \draw (\i+1,0) ellipse (1.2 and 0.35);

\foreach \i in {1,...,7}
  \node at (\i+1,-0.7) {$y_{\i}$};
\end{tikzpicture}
$$

$$
\begin{tikzpicture}
\foreach \i in {1,...,9}
  \fill (\i,0) circle (1.5pt);

\foreach \i in {2,4,6,8}
  \draw (\i,0) ellipse (1.2 and 0.35);
\foreach \i/\x in {1/2,2/4,3/6,4/8}
  \node at (\x,-0.7) {$w_{\i}$};
\end{tikzpicture}
$$
\caption{The generators of $A_9$ in \PRref{Pres3loc} and \PRref{ours}, respectively}\label{y-w}
\end{figure}

We now split each relations set by parity of the indices (so each of \eq{C1*}--\eq{C3*} is duplicated, and \eq{C4*} is quadrupled), and then substitute $y_{2j-1} = w_j$ and $y_{2j} = [w_{j+1},w_j^{-1}]$ as in~\eq{key}. We obtain the following defining relations:

\begin{eqnarray}
w_j^3& =& 1 \quad (j=1,\dots,m); \label{D1o} \\
{}[w_{j+1},w_j^{-1}]^3& =& 1 \quad (j=1,\dots,m-1); \label{D1e} \\
(w_j[w_{j+1},w_j^{-1}])^2 &=& 1 \quad (j=1,\dots,m-1); \label{D2o} \\ 
([w_{j+1},w_j^{-1}]w_{j+1})^2 &=& 1 \quad (j=1,\dots,m-1); \label{D2e} \\ 
(w_j[w_{j+1},w_j^{-1}]w_{j+1})^2 &=& 1 \quad (j=1,\dots,m-1); \label{D3o} \\
{}\ \phantom{xxx}([w_{j+1},w_j^{-1}]w_{j+1}[w_{j+2},w_{j+1}^{-1}])^2\!\!\!\! &=& 1 \quad (j=1,\dots,m-2); \label{D3e}
\\  
{}[w_i,w_j] & =& 1 \quad (1 \leq i,\ i+2 \leq  j\leq m); \label{D4oo}\\
{}[w_i,[w_{j+1},w_j^{-1}]] & =& 1 \quad (1 \leq i < j \leq m-1); \label{D4oe}\\
{}[[w_{i+1},w_i^{-1}],w_j] & =& 1 \quad (1 \leq i, \ i+2 \leq j \leq m); \label{D4eo}\\
{}[[w_{i+1},w_i^{-1}],[w_{j+1},w_j^{-1}]] & =& 1 \quad (1 \leq i, \ i+2 \leq j \leq m\!-\!1).\label{D4ee}
\end{eqnarray}

The relation \eq{D4oo} is prominent. It makes most cases of \eq{D4oe}--\eq{D4ee} redundant, when the participating generators are at a distance. Let us rewrite \eq{D4oo}--\eq{D4ee}, keeping only the nonredundant cases:
\begin{eqnarray}
{}[w_i,w_j] & =& 1 \quad (1 < \abs{j-i}); \label{D4oo'}\\
{}[w_{j},[w_{j+2},w_{j+1}^{-1}]] & =& 1 \quad (j = 1,\dots, m-2); \label{D4oe'}\\
{}[[w_{j+1},w_j^{-1}],w_{j+2}] & =& 1 \quad (j=1,\dots,m-2); \label{D4eo'}\\
{}[[w_{j+1},w_j^{-1}],[w_{j+3},w_{j+2}^{-1}]] & =& 1 \quad (j=1,\dots,m-3). \label{D4ee'}
\end{eqnarray}

Consider the relations \eq{D1e}, \eq{D2o}, \eq{D2e}, \eq{D3o}, which are the ones involving a pair of consecutive generators $a = w_j$ and $b = w_{j+1}$. Notice that by rotating and inverting each of the relations, \eq{D2o} and \eq{D2e} can be read as $(abab^{-1})^2=(baba^{-1})^2 = 1$. Together with \eq{D1o}, which gives $a^3 = b^3 = 1$, we have all the defining relations $\Psi_5(a,b)$. By  \Lref{A_5}, this implies that $\sg{a,b} = \sg{w_j,w_{j+1}} \isom A_5$, proving \eq{D1e} and~\eq{D3o}, thus making them redundant. We thus replace \eq{D1e}--\eq{D3o} by 
\begin{eqnarray}
(w_j w_{j+1} w_j w_{j+1}^{-1})^2 &=& 1 \quad (j=1,\dots,m-1), \label{D2o'} \\ 
(w_{j+1} w_j w_{j+1}w_j^{-1})^2 &=& 1 \quad (j=1,\dots,m-1).\label{D2e'} 
\end{eqnarray}

Next, consider the relations \eq{D3e}, \eq{D4oe'} and \eq{D4eo'}, which are the ones involving three consecutive generators, $a = w_j$, $b = w_{j+1}$ and $c = w_{j+2}$. Also note that by \eq{D4oo'} we have that $[a,c]=1$. Now, Relation~\eq{D4eo'} gives $[[b,a^{-1}],c]=1$, which becomes $[c,[b,a]]=1$ when we conjugate by $a$. Together with \eq{D1o} and the relations on consecutive pairs, given in \eq{D2o'} and \eq{D2e'}, we obtain by \Lref{A_7} all the relations of $A_7$, so $\sg{a,b,c} = \sg{w_j,w_{j+1},w_{j+2}} \isom A_7$. This renders the relations $([b,a^{-1}]b[c,b^{-1}])^2 = [a,[c,b^{-1}]] = 1$, which are \eq{D3e} and \eq{D4oe'} with the above identification, redundant. Consequently, we may replace \eq{D3e}, \eq{D4oe'} and \eq{D4eo'} by 
\begin{equation}\label{D4eo''}
{}[w_{j+2},[w_{j+1},w_j]] = 1 \quad (j=1,\dots,m-2).
\end{equation}

There is one relation involving four consecutive generators, namely \eq{D4ee'}. Note that the commutation relations reduce this relation to $[w_{j+1}w_jw_{j+1}^{-1},w_{j+2}^{-1}w_{j+3}w_{j+2}]=1$. But by \Lref{A_9}, the previous sets include all the defining relations of $A_9$ on $w_j,w_{j+1},w_{j+2},w_{j+3}$, so they imply \eq{D4ee'}. This leaves the relations 
\eq{D1o}, 
\eq{D4oo'}, 
\eq{D2o'}, 
\eq{D2e'}, and \eq{D4eo''}, and these are precisely the relations stated in the theorem.
\end{proof}

In a nutshell, what allows us to transform a $3$-local presentation into a $2$-local one is \Eq{key}.  This can be generalized. 

\begin{rem}\label{OPrem}
Consider an arbitrary Coxeter group~$G$, with generators $s_1,\dots,s_n$ corresponding to the vertices of the Coxeter graph $\Gamma$, with the relations $s_i^2 = 1$ and $(s_i s_j)^{m_{ij}} = 1$, where $(m_{ij})$ is a symmetric matrix, every $m_{ij}\geq 2$, and $i,j$ are connected in $\Gamma$ if and only if $m_{ij}>2$. A presentation for the even part~$G^+$ of the Coxeter group, in terms of the generators $r_{ij} = s_is_j$ corresponding to the edges of $\set{i,j}$ of $\Gamma$ (one for each direction, so that $r_{ji} = r_{ij}^{-1}$), is given in \cite[Prop.~2.2]{OP}, reducing to \PRref{Pres3loc} for the alternating group. 

Suppose the path $\xymatrix@C=10pt{i \ar@{-}[r] & j \ar@{-}[r] & k \ar@{-}[r] & \ell}$ is an induced subgraph of $\Gamma$. Using the universal identity 
$[ab,cd] = ac^b[b,d]a^{-d}c^{-1}$, we have
$$[r_{ji},r_{k\ell}] = [s_js_i,s_ks_\ell] = s_js_k^{s_i}[s_i,s_\ell](s_j^{s_\ell})^{-1}s_k^{-1} = 
s_js_ks_j^{-1}s_k^{-1} = 
(s_js_k)^2;$$ 
so if $m_{jk}$ is odd, then $r_{jk} = s_js_k = [r_{ij},r_{k\ell}]^{(m_{jk}+1)/2}$, and the generator~$r_{jk}$ can be removed from the presentation by substitution. 

Another presentation of $G^+$, based on a fixed generator $s_0$ of $G$, is analyzed in \cite{BRR}.
\end{rem}

\begin{rem}
\Rref{OPrem} yields, in particular, eventually $2$-local presentations for the Coxeter groups of types $\mathsf{B}$ and $\mathsf{D}$. 
\end{rem}

\subsection{A presentation for $A_{2m+2}$}

Every new $3$-cycle in a loose chain adds two points, so the total number of points is necessarily odd. To generate $A_{2m+2}$ we start again from the tight chain $y_1,\dots,y_{2m}$ of \PRref{Pres3loc}, and remove $y_3,\dots,y_{2m-1}$ via \eq{key}, so the resulting chain is loose from $y_2$ onwards, but not at $y_1$, as in \Fref{y-w.even}.

\begin{figure}[!h]
$$
\begin{tikzpicture}
\foreach \i in {1,...,8}
  \fill (\i,0) circle (1.5pt);

\foreach \i in {1,...,6}
  \draw (\i+1,0) ellipse (1.2 and 0.35);

\foreach \i in {1,...,6}
  \node at (\i+1,-0.7) {$y_{\i}$};
\end{tikzpicture}
$$

$$
\begin{tikzpicture}
\foreach \i in {1,...,8}
  \fill (\i,0) circle (1.5pt);

\foreach \x in {2,3,5,7}
  \draw (\x,0) ellipse (1.2 and 0.35);

\foreach \i/\x in {0/2,1/3,2/5,3/7}
  \node at (\x,-0.7) {$w_{\i}$};
\end{tikzpicture}
$$
\caption{The generators of $A_8$ in \PRref{Pres3loc} and \PRref{ours.even}, respectively}\label{y-w.even}
\end{figure}

\setcounter{PRES}{5}
\begin{PRES}\label{ours.even}
The alternating group $A_{2m+2}$ is generated by\break
$w_0,w_1,\dots,w_m$, subject to the following relations: 
\begin{eqnarray}
    w_i^3&=&1 \qquad i\geq 0; \label{VI.1}\\  
(w_0w_1)^2 & = & 1; \label{VI.2} \\
  (w_iw_{i+1}w_iw_{i+1}^{-1})^2 &=& 1 \qquad i>0; \label{VI.4}\\ 
  (w_{i+1}w_iw_{i+1}w_i^{-1})^2 &=& 1 \qquad i>0; \label{VI.5}\\      
{}[w_{i+2},[w_{i+1},w_{i}]]&=&1 \qquad i>0; \label{VI.6}\\
{}[w_i,w_j]&=&1 \qquad \abs{i-j}>1. \label{VI.7}
\end{eqnarray}
\end{PRES}
This presentation is $2$-local by \eq{VI.7}, and stationary for $w_1,\dots,w_m$. 

\begin{proof}[Sketch of proof]
Start with the generators $y_1,\dots,y_{2m}$ of \Pref{Pres3loc}. First consider $\sg{y_2,\dots,y_{2m}} \isom A_{2m+1}$; taking $w_i = y_{2i}$ and removing $y_{2i+1} = [y_{2i+2},y_{2i}^{-1}]$, the proof of \Pref{ours} transforms the relations to \eq{O1*}--\eq{O5*}, which here are $\eq{VI.1}_{i>0}$, \eq{VI.4}--\eq{VI.6}, and $\eq{VI.7}_{i,j>0}$. To obtain a presentation of $A_{2m+2}$, the missing generator $w_0 = y_1$ must satisfy the relations \eq{C1*}--\eq{C4*} for $i = 1$, which are $y_1^3 = 1$, $(y_1y_2)^2 = 1$, $(y_1y_2y_3)^2 = 1$, and $[y_1,y_j]$ for $j\geq 4$. Substituting $y_2 = w_1$ and $y_3 = [w_2,w_1^{-1}]$, the first of these is $\eq{VI.1}_{i=0}$; the second is \eq{VI.2}; and the third is $(w_0 w_1 [w_2,w_1^{-1}])^2=1$, which trivializes by $(w_0w_1)^2=1$ and $[w_0,w_2]=1$. Finally the fact that $w_0$ commutes with $y_4,y_5,\dots$ is equivalent to commuting with $y_4,y_6,\dots$ by \eq{key}, and these are $w_2,w_3,\dots$, providing the missing piece of \eq{VI.6}.
\end{proof}

\section{Applications to amalgamated products}\label{six}

Fix $a,b,c \geq 1$, and consider the set $\set{1,\dots,n}$ where $n = a+b+c$. For any $k$, let $S_{a+k}$ denote the group of permutations on the first $a+k$ points, and $S_{k+c}$ the group of permutations of the final $k+c$ points. For $k=b$, these groups intersect at~$S_b$. What conditions should be imposed on the amalgamated product $S_{a+b} *_{S_b} S_{b+c}$ so it becomes isomorphic to~$S_n$? 

We say that a relation has {\bf{width}}~$\omega$ if it involves~$\omega$ consecutive generators. The key observation here is that if $P$ and $S$ are the prefix and suffix of a series of generators, respectively, and $\card{P \cap S} \geq \omega-1$, then any relation of $\sg{P \cup S}$ of width $\omega$ holds in $\sg{P} *_{\sg{P \cap S}} \sg{P}$.

\begin{thm}\label{61}
    If $b\geq 2$, then $(S_{a+b} *_{S_b} S_{b+c})/[S_{a+1},S_{1+c}] \isom S_{a+b+c}$.
\end{thm}
(By $[S_{a+1},S_{1+b}]$ we mean the normal subgroup generated by---). 
\begin{proof}
Recall that $S_n$ is generated by the Coxeter generators $\s_1,\dots,\s_{n-1}$, subject to the relations $\s_i^2 = 1$, $\s_i\s_{i+1}\s_i = \s_{i+1}\s_1\s_{i+1}$, and $[\s_i,\s_j]=1$ for $\abs{i-j}\geq 2$, where $\s_i = \pair{i}{i+1}$.

The amalgamated product $M = S_{a+b} *_{S_b} S_{b+c}$ identifies the common generators in $S_{a+b} = \sg{\s_1,\dots,\s_{a+b-1}}$ and $S_{b+c} = \sg{\s_{a+1},\dots,\s_{n-1}}$. 

Since each generator of $S_n$ participates in one of the subgroups $S_{a+b}$ and $S_{b+c}$, we have that every $\s_i^2 = 1$ holds in~$M$. Likewise, since $b>1$, every relation of width~$2$ also holds in~$M$. 

Now let $i<j$ be indices with $\abs{i-j}>1$. If $j\leq a+b-1$, then $[\s_i,\s_j]=1$ is a relation in $S_{a+b}$. If $i\geq a+1$, then $[\s_i,\s_j]=1$ is a relation in $S_{b+c}$. The remaining case is when $i\leq a$ and $a+b\leq j$, where $\s_i \in S_{a+1}$ and $\s_j \in S_{1+c}$, so $[\s_i,\s_j] \in [S_{a+1},S_{1+c}]$.
\end{proof}

\begin{rem}
The commutativity relation above is optimal in the sense that modding out by $[S_a,S_{1+c}][S_{a+1},S_c]$ does not suffice, because the relation $[\s_a,\s_{a+b}]=1$ will be missing. 
    
Likewise if $b=1$ (where this relation is not supposed to hold), the braid relation on $\s_a,\s_{a+1}$ would be missing if we divide by the product $[S_a,S_{1+c}][S_{a+1},S_c]$. Note that in this case the orbits under $S_{a+1}$ and $S_{1+c}$ intersect, so these groups do not commute. 
\end{rem}

We now apply the same technique to the local presentations of the alternating groups.

\begin{thm}\label{62}
   If $b \geq 4$ then 
    $(A_{a+b} *_{A_b} A_{b+c})/[A_{a+2},A_{2+c}] \isom A_{a+b+c}$.
\end{thm}
\begin{proof}
\PRref{Pres3loc} provides a presentation for $A_n$ in terms of the generators $y_i = \trip{i}{i+1}{i+2}$, with commuting relations $[y_i,y_j]$ for $\abs{j-i}\geq 3$, and relations of width at most $3$. 
With these generators, $A_{a+b} = \sg{y_1,\dots,y_{a+b-2}}$ and $A_{b+c} = \sg{y_{a+1},\dots,y_{n-2}}$. Also note that $A_b = \sg{y_{a+1},\dots,y_{a+b-2}}$ has $b-2 \geq 2$ generators. 
By the same argument as in \Tref{61}, the relations 
\eq{C1*}--\eq{C3*} hold in $N = A_{a+b} *_{A_b} A_{b+c}$, and it remains to prove the commutation relations. Let $i<j$ be indices with $\abs{i-j}>2$. If $j\leq a+b-2$ then $[y_i,y_j]=1$ in $A_{a+b}$. If $i\geq a+1$ the relation holds in $A_{b+c}$. Finally if $i\leq a$ and $j \geq a+b-1$, then $y_i \in A_{a+2}$ and $y_j \in A_{2+c}$. 
\end{proof}

\begin{rem}
\Rref{Vershik+} reduced the width of \PRref{Pres3loc} to $2$, except for the relation $(y_1y_2y_3)^2=1$. \Tref{62} cannot hold verbatim when $b = 3$ because $A_{a+2}$ and $A_{2+c}$ no longer commute, but reflecting the underlying set of points if needed, its proof gives
$$\mbox{For $b = 3,\qquad $}
    (A_{a+b} *_{A_b} A_{b+c})/[A_{a+2},A_{1+c}][A_{a+1},A_{2+c}] \isom A_{a+b+c},$$
for all $a,c \geq 1$, with the exception of $a=c=1$. In this exceptional case the left-hand side is the amalgamated product $$A_4 *_{A_3} A_4 = \pres{y_1,y_2,y_3}{y_i^3=1, (y_1y_2)^2=(y_2y_3)^2=1},$$ in which the order of $y_1y_3$ is infinite. 
\end{rem}

The longer spread of our $2$-local presentation forces a stronger assumption (namely $b \geq 5$), but it allows  weaker commutativity relations: $[A_{a+2},A_{2+c}]$ is replaced by $[A_{a+1},A_{1+c}]$.

\begin{thm}\label{63.new}
Let $a,c\geq 2$, and $b\geq 5$. Then $$\left(A_{a+b}\ast_{A_b}A_{b+c}\right)\big/[A_{a+1},A_{1+c}]\cong A_{a+b+c}.$$
\end{thm}

\begin{proof}
We shall construct a loose chain of $3$-cycles adapted to the three blocks $\set{1,\ldots,a}$, $\set{a+1,\ldots,a+b}$, and $\set{a+b+1,\ldots,n}$.
For $i = 1,\dots n-2$, let $y_i=(i\ i+1\ i+2)$. 
We choose an increasing sequence
$$1=s_0<s_1<\cdots<s_m=n-2$$
as follows. First go from $1$ to $a+1$ by steps of size $2$, except that if $a$ is odd we take one initial step of size $1$. Next go from $a+1$ to $a+b-2$ by steps of size $2$, except that if $b$ is even we take one initial step of size $1$. Finally go from $a+b-2$ to $n-2$ by first taking a step of size $2$, then steps of size $2$, except that if $c$ is odd the final step has size $1$.

Thus every step $s_{i+1}-s_i$ is either $1$ or $2$, no two steps of size $1$ are adjacent, and there are $r,t$ such that $s_r=a+1$ and $s_t=a+b-2$.
Put
$$w_i=y_{s_i}=(s_i\ s_i+1\ s_i+2).$$
The chain $w_0,\ldots,w_m$ is loose except at isolated tight links. There may be a tight link at the beginning, one inside the middle block, and one at the end. The middle tight link occurs exactly when $b$ is even.

We now observe that for any such chain, obtained from the tight chain by deleting every other tight generator and keeping only isolated tight links, the alternating group on the covered interval has a presentation on the corresponding $w_i$'s with the following properties:

\begin{enumerate}
\item non-neighbouring generators commute:
$$[w_i,w_j]=1\qquad\text{for } |i-j|>1;$$
\item all other defining relations are local: they are supported on at most three consecutive $w$'s, except possibly for the single compatibility relation around an internal tight link, which is supported on the four consecutive generators surrounding that tight link.
\end{enumerate}

This is exactly the passage from Presentation~\ref{Pres3loc} to the loose-chain Presentations \ref{ours} and \ref{ours.even}: when $s_{i+1}=s_i+2$, the omitted tight generator is removed using
$$y_{s_i+1}=[y_{s_i+2},y_{s_i}^{-1}],$$
while a retained adjacent pair $s_{i+1}=s_i+1$ gives the exceptional tight link of Presentation~\ref{ours.even}, or its mirror image. Since the tight links in our chain are isolated, the same Tietze transformations apply block by block.

The same loose-chain presentation fact applied to consecutive subchains gives
$$A_{a+b}=\langle w_0,\ldots,w_t\rangle,$$
$$A_b=\langle w_r,\ldots,w_t\rangle,$$
and
$$A_{b+c}=\langle w_r,\ldots,w_m\rangle.$$
Thus the amalgamated product $A_{a+b}*_{A_b}A_{b+c}$ identifies precisely the common loose subchain $w_r,\ldots,w_t$.

We now show that by adding the commutation relations implied by $[A_{a+1},A_{1+c}]=1$, we get a presentation of $A_n$.

First consider the non-commutation relations, namely the local relations involving consecutive generators. Any relation supported on a window of at most three consecutive $w$'s is contained either in the left subchain $w_0,\ldots,w_t$ or in the right subchain $w_r,\ldots,w_m$. Indeed, the common subchain $w_r,\ldots,w_t$ has at least two generators, because $b\geq 5$. Therefore a window of length at most $3$ cannot start strictly before $r$ and end strictly after $t$.

There is only one possible kind of relation of width $4$: the compatibility relation surrounding an internal tight link. Such an internal tight link occurs only when $b$ is even, and then it is placed inside the middle block, beginning at $s_r=a+1$. In that case the common subchain contains at least three generators. Indeed, for $b=6$ it is
$$a+1,\ a+2,\ a+4,$$
and for larger even $b$ it contains still more. Hence any width-$4$ relation surrounding the middle tight link is also contained entirely in the left factor or entirely in the right factor. Therefore, all non-commutation relations of the loose-chain presentation hold.

It remains to check the commutation relations $[w_i,w_j]=1$ for $i<j$ where $j-i>1$.
If $j\leq t$, then both $w_i$ and $w_j$ lie in $A_{a+b}$, so the relation holds in the left factor. If $i\geq r$, then both $w_i$ and $w_j$ lie in $A_{b+c}$, so the relation holds in the right factor. Thus the only remaining case is
$$i<r,\qquad j>t.$$

By the construction of the sequence $s_0,\ldots,s_m$, the step immediately before $a+1=s_r$ has size $2$. Hence
$s_{r-1}=a-1$. 
Therefore, if $i<r$, then $s_i\leq a-1$, and so
$w_i=(s_i\ s_i+1\ s_i+2)\in A_{a+1}$. Similarly, the step immediately after $a+b-2=s_t$ has size $2$. Hence
$s_{t+1}=a+b$. Therefore, if $j>t$, then $s_j\geq a+b$, and so
$w_j=(s_j\ s_j+1\ s_j+2)\in A_{1+c}$. 
But we assume $[A_{a+1},A_{1+c}]=1$. Hence
$[w_i,w_j]=1$ also in the remaining case.
\end{proof}

\begin{rem}
Let $b \geq 5$. The proof of \Tref{63.new} holds for $a=1$ or $c=1$, except for the concluding statement $w_i \in A_{a+1}$ or $w_j \in A_{1+c}$. When corrected, we also have:
$$\mbox{For $a=1$, $c>1$}: \qquad (A_{a+b} *_{A_b} A_{b+c})/[A_{a+2},A_{1+c}] \isom A_{a+b+c};$$
$$\mbox{For $a>1$, $c=1$}: \qquad (A_{a+b} *_{A_b} A_{b+c})/[A_{a+1},A_{2+c}] \isom A_{a+b+c};$$
the statement for $a=c=1$ is subsumed by \Tref{62}.
\end{rem}

\end{document}